\documentclass[12pt]{amsart}
\usepackage{amssymb,amsmath,amsthm,mathrsfs,multirow,xcolor,framed,url}
\let\plainbibcite\bibcite
\usepackage[pdftex,
         pdfauthor={Rong Chen},
         pdftitle={Canonical Ramanujan-type congruences for generalized Frobenius partitions},
         pdfsubject={MATHEMATICS},
         pdfkeywords={Generalized Frobenius partitions, congruences, modular forms},
         pdfproducer={Latex with hyperref},
         pdfcreator={pdflatex}]{hyperref}
\let\bibcite\plainbibcite
\newtheorem{theorem}{Theorem}[section]
\newtheorem{lemma}[theorem]{Lemma}
\newtheorem{cor}[theorem]{Corollary}
\newtheorem{conj}[theorem]{Conjecture}
\newtheorem{prop}[theorem]{Proposition}

\theoremstyle{definition}

\theoremstyle{remark}
\newtheorem*{remark}{Remark}

\numberwithin{equation}{section}

\newcommand\nutwid{\overset {\text{\lower 3pt\hbox{$\sim$}}}\nu}

\newcommand\Z{\mathbb{Z}}

\allowdisplaybreaks

\newcommand\omycite[1]{}

\newcommand{\beqs}{\begin{equation*}}
\newcommand{\eeqs}{\end{equation*}}
\newcommand{\beq}{\begin{equation}}
\newcommand{\eeq}{\end{equation}}

\newcommand{\B}{\mathfrak B}
\newcommand{\F}{\mathbb F}
\newcommand{\cp}{c\psi}
\newcommand{\cf}{c\phi}

\makeatletter
\@ifundefined{subjclassname@2020}{%
  \@namedef{subjclassname@2020}{\textup{2020} Mathematics Subject Classification}}{}
\makeatother

\begin{document}
\title[Canonical congruences for generalized Frobenius partitions]{Canonical Ramanujan-type congruences for generalized Frobenius partitions}

\author{Rong Chen}
\address{Department of Mathematics, Shanghai Normal University, Shanghai,
People's Republic of China}
\email{rchen@shnu.edu.cn}



\date{}


\begin{abstract}
The functions $\cp_{k,\beta}(n)$ generalize the $k$-colored Frobenius
partition function $\cf_k(n)$. For each $k$, we determine all primes
$\ell$ not dividing $6k$ for which a canonical Ramanujan-type congruence
modulo $\ell$ holds for every admissible $\beta$.
For $k$ prime, the same classification holds for each fixed $\beta$.
\end{abstract}

\maketitle

\section{Introduction}

Let $p(n)$ denote the number of partitions of $n$. In 1919,
Ramanujan~\cite{RamPapers} discovered and later proved that
\begin{align}
 p(5n+4)&\equiv0\pmod5,\label{ram5}\\
 p(7n+5)&\equiv0\pmod7,\label{ram7}\\
 p(11n+6)&\equiv0\pmod{11}.\label{ram11}
\end{align}

In his 1984 Memoir on generalized Frobenius partitions, Andrews
\cite{Andrews} introduced the function $\cf_k(n)$, which counts the
$k$-colored Frobenius partitions of $n$. In particular, $\cf_1(n)=p(n)$.
Andrews also proved that
\begin{equation}\label{andrews5}
 \cf_2(5n+3)\equiv0\pmod5.
\end{equation}
In 2014, Garvan and Sellers \cite{GS} extended
\eqref{ram5}--\eqref{andrews5} to an arbitrarily large number of colors.
They obtained several families of congruences, one of which is
$$
 \cf_{5N+1}(5n+4)\equiv0\pmod5\qquad(N\ge0).
$$
Later, Zhang and Wang \cite{ZW} found the congruence
\begin{equation}\label{zw7}
 \cf_4(7n+6)\equiv0\pmod7.
\end{equation}

These examples lead naturally to the problem of determining, for each
positive integer $k$, all primes $\ell$ and integers $0\le\delta<\ell$
for which
\begin{equation}\label{cphiram}
 \cf_k(\ell n+\delta)\equiv0\pmod\ell.
\end{equation}
For $k=1$, Kiming and Olsson \cite{KO} showed that if $\ell\ge5$ and
\eqref{cphiram} holds, then $24\delta\equiv1\pmod\ell$.
Using this result, Ahlgren and Boylan \cite{AB} proved that
\eqref{ram5}--\eqref{ram11} are the only congruences of the form
\eqref{cphiram} in this case. For $k=2$, Dewar \cite{Dewar}
showed that the only such congruences are \eqref{andrews5} and
$\cf_2(2n+1)\equiv0\pmod2$.

Choi \cite{Choi} proved that for each fixed $k$ there are only finitely
many primes $\ell$ for which \eqref{cphiram} holds for some $\delta$.

For arbitrary positive integers $k$, Garthwaite and Jameson \cite{GJ}
obtained the following analogue of the result of Kiming and Olsson
for $p(n)$. If $\ell\nmid6k$ and $\left(\frac{k(k-24)}{\ell}\right)=-1$,
then \eqref{cphiram} can hold only if
\begin{equation}\label{cphires}
 24\delta\equiv k\pmod\ell,
\end{equation}
where $\left(\frac{\cdot}{\ell}\right)$ denotes the Legendre symbol.
For primes $k$ and $\ell$ with $\ell>k\ge5$, Ahlgren and Castillo
\cite[Proposition~3.1]{AC} showed that \eqref{cphiram} implies \eqref{cphires}
without the restriction on the Legendre symbol.

For $k=5,7,11$, Kolitsch \cite{Kol1,Kol2} proved that
\begin{equation}\label{kol}
 \cf_k(n)=p\left(\frac{n}{k}\right)+k\,p\left(kn-\frac{k^2-1}{24}\right),
\end{equation}
where $p(x)=0$ unless $x$ is a nonnegative integer.
As Ahlgren, Andersen and Dicks \cite{AAD} observed, \eqref{kol} and
\eqref{ram5}--\eqref{ram11} yield six congruences of the form
\eqref{cphiram}, one for each ordered pair of distinct primes
$k,\ell\in\{5,7,11\}$ with $\delta$ given by \eqref{cphires}.
Ahlgren and Castillo \cite[Theorem~1.1]{AC}
proved that for $k=5,7,11$ and $\ell\nmid6k$ these are the only
congruences of the form \eqref{cphiram}. They also showed that there
are no such congruences for $k=13$ and $\ell\nmid6k$.
They further remarked in \mbox{\cite[p.~2]{AC}}
that it should be possible ``with much more effort to use the techniques
of this paper to prove the nonexistence of congruences'' of this type
for larger numbers of colors.

In this paper we develop a unified approach to this problem for arbitrary $k$.
In particular, for $k$ prime and $\ell\nmid6k$, we determine all such
congruences with $\delta$ satisfying \eqref{cphires}.

Jiang, Rolen and Woodbury \cite{JRW} considered a generalization of
Andrews' $k$-colored Frobenius partitions. For a positive integer $k$
and $\beta\in\B_k:=\{r\in k/2+\Z:0\le r\le k/2\}$, let
$\cp_{k,\beta}(n)$ denote the number of $(k,\beta)$-colored Frobenius
partitions of $n$. In particular, $\cp_{k,k/2}(n)=\cf_k(n)$, with
the convention that $\cp_{k,k/2}(0)=1$.

For $k=2$, we have $\B_2=\{0,1\}$ and $\cp_{2,1}(n)=\cf_2(n)$.
Paule and Radu \cite{PR} proved an infinite family of congruences
modulo powers of $5$ for $\cp_{2,1}(n)$ beginning with \eqref{andrews5}.
Using an isomorphism between two rings of modular functions on $X_0(20)$,
Garvan, Sellers and Smoot \cite{GSS} deduced from it a corresponding
family for $\cp_{2,0}(n)$ beginning with
\begin{equation}\label{psi20}
 \cp_{2,0}(5n+4)\equiv0\pmod5.
\end{equation}
At the end of their paper, Garvan, Sellers and Smoot \cite[Section~7]{GSS}
raised five questions, the third of which reads as follows.
\begin{enumerate}
\item[(3)] Do similar systems of congruence families exist for more general
$\cp_{k,\beta}(n)$, especially by holding a given $k$ fixed and varying $\beta$?
\end{enumerate}

In a previous paper, the author and Zhu \cite{CZ} addressed the first three of these questions.
Let $q:=e^{2\pi i\tau}$, where $\operatorname{Im}\tau>0$, and let
$C\Psi_{k,\beta}(q):=\sum_{n\ge0}\cp_{k,\beta}(n)q^n$.
They proved in \cite[Theorem~4.2]{CZ} that for fixed $k$ the functions
\begin{equation}\label{fk}
 f_{k,\beta}(\tau):=q^{k/12-\beta^2/(2k)}C\Psi_{k,\beta}(q)
 \qquad(\beta\in\B_k)
\end{equation}
are permuted, up to roots of unity, by the weight $-1/2$ slash
operators associated with matrices in $\Gamma_0(k)$. They also showed
how, under suitable conditions, a family of congruences for
$\cp_{k,\beta}(n)$ can be deduced from one for $\cp_{k,\beta'}(n)$.

Using the transformation formulas in \cite{CZ}, Wang and Wang \cite[Theorem~1.1]{WW}
proved congruences modulo powers of $7$ for $\cp_{4,\beta}(n)$ with
$\beta=0,1,2$.
For $\beta=2$ the first congruence is \eqref{zw7}, while for
$\beta=0,1$ the corresponding congruences are
\begin{align}
 \cp_{4,0}(7n+2)&\equiv0\pmod7,\label{psi40}\\
 \cp_{4,1}(7n+3)&\equiv0\pmod7.\label{psi41}
\end{align}

For $(k,\ell)=(2,5)$, \eqref{andrews5} and \eqref{psi20} give a
congruence modulo $\ell$ for each $\beta\in\B_k$. The same is true
for $(k,\ell)=(4,7)$ by \eqref{zw7}, \eqref{psi40} and \eqref{psi41}.
In each case the residue $\delta$ in $\ell n+\delta$ is congruent
modulo $\ell$ to $\beta^2/(2k)-k/12$, the negative of the initial
exponent of $q$ in \eqref{fk}.

Our main result determines when congruences of this type hold
simultaneously for all $\beta\in\B_k$. It gives a partial answer to
the third question of Garvan, Sellers and Smoot.

\begin{theorem}\label{main}
Let $\ell$ be a prime with $\ell\nmid6k$. The canonical Ramanujan-type
congruence
\begin{equation}\label{canonical}
 \cp_{k,\beta}(\ell n+\delta_{\ell,k,\beta})\equiv0\pmod \ell
\end{equation}
holds for all $\beta\in\B_k$ if and only if one of the following
conditions is satisfied.
\begin{enumerate}
\item[\textup{(i)}] $\ell=5$, $k\equiv1,2\pmod5$,
\item[\textup{(ii)}] $\ell=7$, $k\equiv1,4,5\pmod7$,
\item[\textup{(iii)}] $\ell=11$, $k\equiv1,5,7\pmod{11}$.
\end{enumerate}
\end{theorem}

Here $\delta_{\ell,k,\beta}$ is defined for all $\beta\in k/2+\Z$ as
the least nonnegative solution of
\begin{equation}\label{delta}
 24k\delta_{\ell,k,\beta}\equiv12\beta^2-2k^2\pmod \ell.
\end{equation}
Following Rolen's terminology for the smallest parts
function \cite[Eq.~(1.1)]{Rolen}, we call a congruence of the form
\eqref{canonical} a canonical Ramanujan-type congruence.

Ramanujan's three congruences \eqref{ram5}--\eqref{ram11}
imply all the congruences corresponding to the eight equivalence classes
of pairs $(\ell,k)$ in Theorem~\ref{main}.
For example, Ahlgren, Andersen and Dicks \cite{AAD} deduced from
\eqref{ram7} and \eqref{kol} that
$$
 \cf_5(7n+4)\equiv0\pmod7.
$$
In the course of proving Theorem~\ref{main}, we obtain an analogue of
\eqref{kol} for $\beta\in\B_k$ with $\beta<k/2$. Using both identities,
we deduce from \eqref{ram7} that
$$
 \cp_{5,\beta}(7n+\delta_{7,5,\beta})\equiv0\pmod7
 \qquad(\beta\in\B_5).
$$

Combining Theorem~\ref{main} with the transformation formulas of the
author and Zhu \cite{CZ} and a theorem of Raum \cite{Raum}, we show
that for $k$ prime the classification in Theorem~\ref{main} also holds
for each fixed $\beta\in\B_k$ (see Proposition~\ref{single}).

For canonical congruences, the case $\beta=k/2$ of
Proposition~\ref{single} extends a result of Ahlgren and Castillo
\cite{AC} to all prime values of $k$. More precisely, if $k$ and
$\ell$ are primes with $\ell\nmid6k$, then the congruence
$$
 \cf_k(\ell n+\delta_{\ell,k,k/2})\equiv0\pmod\ell
$$
holds if and only if one of the conditions \textup{(i)}--\textup{(iii)}
of Theorem~\ref{main} is satisfied.

The proof of Theorem~\ref{main} suggests that it may be easier to
rule out canonical congruences that hold simultaneously for all
members of a family than to rule out such congruences for a single
member. The transformation formulas for a generating function may
allow one to view it, up to a power of $q$, as a component of a
weakly holomorphic vector-valued modular form. If the components
are the theta coefficients of a Jacobi form, our method may yield
a classification analogous to Theorem~\ref{main}. Under suitable
conditions, one may then use the transformation formulas and
Raum's theorem \cite[Theorem~2.2]{Raum} to show that a congruence for one
component implies corresponding congruences for all the others.

\subsection*{Notation}
Throughout the remainder of this paper, $k$ and $\ell$ are as in
Theorem~\ref{main}. Let $\zeta:=e^{2\pi iz}$ and
\begin{equation}\label{Fk}
 F_k(\tau,z):=\zeta^{k/2}\prod_{j\ge1}(1+\zeta q^j)^k(1+\zeta^{-1}q^{j-1})^k.
\end{equation}
Jiang, Rolen and Woodbury \cite[Theorem~1]{JRW} showed that
$[\zeta^\beta]F_k=C\Psi_{k,\beta}(q)$ for $\beta\in\B_k$.
More generally, for $r\in k/2+\Z$ and
$\beta:=\min_{j\in\Z}|r-kj|\in\B_k$, a straightforward calculation using
\eqref{fk} and \eqref{Fk} gives
\begin{equation}\label{coeff}
 [\zeta^r]F_k=q^{(r^2-\beta^2)/(2k)}C\Psi_{k,\beta}(q)
             =q^{r^2/(2k)-k/12}f_{k,\beta}(\tau).
\end{equation}

To extract the terms corresponding to \eqref{canonical}, let
\begin{equation}\label{star}
 F_k^*(\tau,z):=\sum_{\substack{r\in k/2+\Z,\ n\ge0\\ n\equiv\delta_{\ell,k,r}\pmod \ell}}
    \bigl([q^n\zeta^r]F_k\bigr)q^n\zeta^r.
\end{equation}
It follows from \eqref{delta}, \eqref{coeff} and \eqref{star} that
\begin{equation}\label{starcoeff}
 [\zeta^r]F_k^*=q^{(r^2-\beta^2)/(2k)}
     \sum_{n\ge0}\cp_{k,\beta}(\ell n+\delta_{\ell,k,\beta})q^{\ell n+\delta_{\ell,k,\beta}}.
\end{equation}
For $r\in\B_k$ we have $\beta=r$. Hence \eqref{canonical} holds for all
$\beta\in\B_k$ if and only if $F_k^*\equiv0\pmod \ell$.

For $n\ge2$, let $E_{2n}$ denote the normalized Eisenstein series of weight
$2n$ on $\mathrm{SL}_2(\Z)$, and let
\begin{equation}\label{eisen}
 E_2:=1-24\sum_{n\ge1}\frac{nq^n}{1-q^n}.
\end{equation}
See \cite[pp.~14 and~21]{Zagier}.

\subsection*{Organization}
In Section~\ref{sec:diff} we establish a differential congruence for the
functions $f_{k,\beta}$ (Theorem~\ref{diffthm}).
Section~\ref{sec:main} is devoted to the proof of Theorem~\ref{main}.
In Section~\ref{sec:misc} we discuss congruences for a fixed $\beta$
and present some questions and conjectures for further work.

\subsection*{AI Declaration}
The author had a series of discussions with GPT6.2~Astra during
the preparation of this manuscript. These discussions led to a
simpler derivation of the differential congruence \eqref{diffeq},
which is central to the proof of Theorem~\ref{main}.

In an earlier version of the manuscript, the author treated the
functions $f_{k,\beta}$ separately, following the argument of
Ahlgren and Castillo \cite[Proposition~3.2]{AC} and using the
differential operator of Swinnerton-Dyer \cite[Eq.~(15)]{SD}
in the form
$$
 \partial F=\left(12\theta_\tau-\frac{\ell-1}{2}E_2\right)F,\qquad
 \partial^2F=\left(12\theta_\tau-\frac{\ell+3}{2}E_2\right)\partial F,
$$
where $F=f_{k,\beta}$ and $\theta_\tau=q\,d/dq$.
The transformation formulas obtained in earlier joint work with
Zhu \cite{CZ} were then used to show that $a$ and $b$ in
\eqref{diffeq} could be chosen independently of $\beta$.

The use of the operator $L_h$ defined in \eqref{Lh} instead of
$\partial$ allows the functions $f_{k,\beta}$ to be treated
simultaneously without recourse to these transformation formulas.
As a consequence, the reader can follow the entire proof of
Theorem~\ref{main} without any prior knowledge of modular
transformations. In fact, if the cited results are taken for granted, no prior knowledge of modular forms is required.

The discussions also contributed to the simplification of the
proofs and the improvement of the exposition. GPT6.2~Astra drew
the author's attention to several references that might otherwise
have been overlooked, including the work of Oberdieck \cite{Ober}.
The manuscript is thus shorter than originally anticipated and,
the author hopes, more readable.

Section~\ref{sec:diff} is devoted entirely to the proof of
\eqref{diffeq}. Readers willing to accept Theorem~\ref{diffthm}
without proof may proceed directly to Section~\ref{sec:main}.

The author has read, understood, and verified all the proofs and
takes full responsibility for the mathematical content of this
manuscript.

\section{A differential congruence}\label{sec:diff}

Throughout this section, $1\le k<\ell$.
We show that if \eqref{canonical} holds for all $\beta\in\B_k$, then the
$f_{k,\beta}$ satisfy the same differential congruence.

For $h\in\tfrac12\Z$, define
\begin{equation}\label{Lh}
 L_h:=12\theta_\tau+k-\frac6k\theta_z^2-\left(h-\frac12\right)E_2,
\end{equation}
where $\theta_x:=(2\pi i)^{-1}\partial/\partial x$.
For $r\in k/2+\Z$ and any series $F(q)$ independent of $\zeta$, we have
\begin{equation}\label{normalize}
 L_h\bigl(q^{r^2/(2k)-k/12}\zeta^r F\bigr)
 =q^{r^2/(2k)-k/12}\zeta^r
       \bigl(12\theta_\tau-(h-\tfrac12)E_2\bigr)F.
\end{equation}
For $h,s\in\tfrac12\Z$ and any two series $f(q,\zeta)$ and $g(q,\zeta)$,
it follows from the Leibniz rule for $\theta_\tau$ and $\theta_z$ that
\begin{equation}\label{product}
 L_h(fg)=gL_s(f)+f\left(12\theta_\tau-\frac6k\theta_z^2-(h-s)E_2\right)g
       -\frac{12}{k}\theta_z(f)\theta_z(g).
\end{equation}

For any integer $h$, let
$$
 M_h:=\operatorname{Span}_{\F_\ell}\{E_4^aE_6^b\bmod \ell:4a+6b=h,\ a,b\ge0\}.
$$
This is the space of reductions modulo $\ell$ of modular forms of weight $h$
on $\mathrm{SL}_2(\Z)$ with $\ell$-integral rational coefficients
\cite[p.~21]{SD}. Parts (i) and (ii) below follow from Swinnerton-Dyer
\cite[Lemma~3 and Theorem~2(i)]{SD}, respectively, and (iii) from
\cite[Theorem~2(i), (iii) and Lemma~5(i)]{SD}.

\begin{lemma}\label{sd}
Let $h$ be an integer.
\begin{enumerate}
\item[\textup{(i)}] $(12\theta_\tau-hE_2)M_h\subseteq M_{h+2}$.
\item[\textup{(ii)}] $M_h\subseteq M_{h+\ell-1}$ and $E_2M_h\subseteq M_{h+\ell+1}$.
\item[\textup{(iii)}] If $g\in M_h$ and $E_2g\in M_{h+2}$, then $g\in M_{h-\ell+1}$.
\end{enumerate}
\end{lemma}

To obtain corresponding results for $L_h$, let
\begin{equation}\label{X}
 X:=\frac{E_2}{12}-\theta_z\left(\frac{\theta_z(F_1)}{F_1}\right)
   =\frac{1}{(2\pi i)^2}\wp\left(z+\frac12;\tau\right),
\end{equation}
where $\wp(z;\tau)$ denotes the classical Weierstrass elliptic function
associated with the lattice $\Z+\tau\Z$. For each integer $h$, let
\begin{equation}\label{V}
 V_h:=\left\{F_k\sum_{0\le2j\le k}g_jX^j:g_j\in M_{h-2j}\right\}.
\end{equation}
In $V_h$ we regard $F_k$ and $X$ as power series in $q$ over
$\F_\ell(\zeta^{1/2})$. In particular,
$[q^0]F_k=(\zeta^{1/2}+\zeta^{-1/2})^k$ is nonzero in $\F_\ell(\zeta^{1/2})$.

\begin{lemma}
For every integer $h$, we have
\begin{equation}\label{stable}
 L_h(V_h)\subseteq V_{h+2}.
\end{equation}
Moreover,
\begin{equation}\label{span}
 V_4=\operatorname{Span}_{\F_\ell}\{E_4F_k,\,L_2L_0(F_k)\}.
\end{equation}
\end{lemma}

\begin{proof}
Since $\cp_{1,1/2}(n)=p(n)$, it follows from \eqref{fk} that
\begin{equation}\label{fone}
 f_{1,1/2}(\tau)=q^{-1/24}\prod_{n\ge1}(1-q^n)^{-1}.
\end{equation}
Logarithmically differentiating \eqref{fone} and using \eqref{eisen}, we obtain
\begin{equation}\label{dfone}
 \frac{\theta_\tau(f_{1,1/2})}{f_{1,1/2}}
 =-\frac1{24}+\sum_{n\ge1}\frac{nq^n}{1-q^n}=-\frac{E_2}{24}.
\end{equation}
Taking $k=1$ in \eqref{coeff}, we have
\begin{equation}\label{Fone}
 F_1=f_{1,1/2}\sum_{r\in1/2+\Z}q^{r^2/2-1/12}\zeta^r.
\end{equation}
Applying \eqref{normalize} with $k=1$ and $h=0$ to \eqref{Fone}
and using \eqref{dfone}, we obtain
\begin{equation}\label{heat}
 \left(12\theta_\tau+1-6\theta_z^2+\frac12 E_2\right)F_1=0.
\end{equation}
Since $F_k=F_1^k$, it follows from \eqref{Lh}, \eqref{heat} and \eqref{X} that
\begin{equation}\label{LF}
 L_0(F_k)=(k-1)F_k\left(6\theta_z\left(\frac{\theta_z(F_1)}{F_1}\right)
      -\frac12 E_2\right)=-6(k-1)F_kX.
\end{equation}
We omit the direct calculation of the following identities, which follow
from Oberdieck's formulas
\cite[p.~432]{Ober}
upon replacing $z$ by $z+1/2$.
\begin{align}
 \theta_\tau(X)
   &=2X^2+\frac16 E_2X+\frac{\theta_z(F_1)}{F_1}\theta_z(X)-\frac1{36}E_4,
      \label{tauX}\\
 \bigl(\theta_z(X)\bigr)^2
   &=4X^3-\frac1{12}E_4X+\frac1{216}E_6,\label{zX}\\
 \theta_z^2(X)&=6X^2-\frac1{24}E_4.\label{zzX}
\end{align}
For $j\ge0$, we deduce from \eqref{zX} and \eqref{zzX} that
\begin{equation}\label{power}
\begin{aligned}
 \theta_z^2(X^j)
 &=jX^{j-1}\theta_z^2(X)+j(j-1)X^{j-2}\bigl(\theta_z(X)\bigr)^2\\
 &=2j(2j+1)X^{j+1}-\frac{j(2j-1)}{24}E_4X^{j-1}
     +\frac{j(j-1)}{216}E_6X^{j-2}.
\end{aligned}
\end{equation}
Since $\theta_z(F_k)/F_k=k\theta_z(F_1)/F_1$, it follows from
\eqref{product} with $h=2j$ and $s=0$, and from \eqref{LF}, that
\begin{equation}\label{action1}
\begin{aligned}
 \frac{L_{2j}(F_kX^j)}{F_k}
 &=12jX^{j-1}\left(\theta_\tau(X)-\frac{\theta_z(F_1)}{F_1}\theta_z(X)
                 -\frac16 E_2X\right)\\
 &\quad-\frac6k\theta_z^2(X^j)-6(k-1)X^{j+1}.
\end{aligned}
\end{equation}
By \eqref{tauX} and \eqref{power}, \eqref{action1} simplifies to
\begin{equation}\label{action}
\begin{aligned}
 L_{2j}(F_kX^j)
 &=-\frac6k(k-2j)(k-2j-1)F_kX^{j+1}\\
 &\quad+\frac{j(6j-4k-3)}{12k}E_4F_kX^{j-1}
      -\frac{j(j-1)}{36k}E_6F_kX^{j-2}.
\end{aligned}
\end{equation}

Let $0\le2j\le k$ and $g\in M_{h-2j}$. Since $\theta_z(g)=0$,
\eqref{product} with $s=2j$ gives, over $\F_\ell$,
\begin{equation}\label{actg}
 L_h(F_kgX^j)=gL_{2j}(F_kX^j)
    +F_kX^j\bigl(12\theta_\tau-(h-2j)E_2\bigr)g.
\end{equation}
By Lemma~\ref{sd}\textup{(i)},
$\bigl(12\theta_\tau-(h-2j)E_2\bigr)g\in M_{h-2j+2}$.
Moreover, $E_4g\in M_{h-2j+4}$ and $E_6g\in M_{h-2j+6}$.
The coefficient of $F_kX^{j+1}$ in \eqref{action} vanishes for
$j=\lfloor k/2\rfloor$. Hence $L_h(F_kgX^j)\in V_{h+2}$ by \eqref{actg}.
This proves~\eqref{stable}.

By \eqref{LF} and \eqref{action} with $j=1$,
\begin{equation}\label{double}
\begin{aligned}
 L_2L_0(F_k)&=-6(k-1)L_2(F_kX)\\
 &=\frac{36(k-1)(k-2)(k-3)}{k}F_kX^2
 +\frac{(k-1)(4k-3)}{2k}E_4F_k.
\end{aligned}
\end{equation}
Since $M_2=\{0\}$, it follows from \eqref{V} that $V_4$ is spanned by
$E_4F_k$ for $1\le k<4$ and by $E_4F_k$ and $F_kX^2$ for $4\le k<\ell$.
The coefficient of $F_kX^2$ in \eqref{double} vanishes modulo $\ell$
if and only if $k=1,2,3$. This proves \eqref{span}.
\end{proof}

\begin{lemma}\label{lemfil}
For every integer $h$, we have
$$
 V_h\subseteq V_{h+\ell-1},\qquad L_{1/2}(V_h)\subseteq V_{h+\ell+1}.
$$
If $2h\not\equiv1\pmod \ell$, then
\begin{equation}\label{fil}
 L_{1/2}\bigl(V_h\setminus V_{h-(\ell-1)}\bigr)
 \subseteq V_{h+\ell+1}\setminus V_{h+2}.
\end{equation}
\end{lemma}

\begin{proof}
Let $G\in V_h$. By \eqref{V}, we have
\begin{equation}\label{Gexp}
 G=F_k\sum_{0\le2j\le k}g_jX^j,\qquad g_j\in M_{h-2j}.
\end{equation}
Since $F_k\ne0$, two distinct expressions for $G$ of the form
\eqref{Gexp} over $\F_\ell[[q]]$ would give
\begin{equation}\label{Gdiff}
 \sum_{0\le2j\le k}a_jX^j=0
\end{equation}
for some $a_j\in\F_\ell[[q]]$, not all zero.
Let $n$ be the least nonnegative integer for which $[q^n]a_j\ne0$ for some $j$.
By \eqref{Fk}, \eqref{eisen} and \eqref{X},
\begin{equation}\label{Xconst}
 [q^0]X=\frac1{12}-\frac{\zeta}{(1+\zeta)^2}.
\end{equation}
Since $n$ is minimal, the coefficient of $q^n$ in \eqref{Gdiff} gives
$\sum_{0\le2j\le k}([q^n]a_j)([q^0]X)^j=0$.
By \eqref{Xconst}, $[q^0]X$ is a nonconstant rational function of $\zeta$,
hence transcendental over $\F_\ell$. Thus $[q^n]a_j=0$ for all $j$,
a contradiction. This proves uniqueness in \eqref{Gexp} over $\F_\ell[[q]]$.

By \eqref{V} and Lemma~\ref{sd}\textup{(ii)}, $V_h\subseteq V_{h+\ell-1}$
and $E_2G\in V_{h+\ell+1}$. Since $L_h(G)\in V_{h+2}\subseteq V_{h+\ell+1}$
by \eqref{stable}, \eqref{Lh} gives
\begin{equation}\label{Lsplit}
 L_{1/2}(G)=L_h(G)+\left(h-\frac12\right)E_2G\in V_{h+\ell+1}.
\end{equation}

Suppose now that $G\notin V_{h-(\ell-1)}$. By \eqref{V} and \eqref{Gexp},
$g_j\notin M_{h-2j-(\ell-1)}$ for some $j$. Then $E_2g_j\notin M_{h-2j+2}$ by Lemma~\ref{sd}\textup{(iii)}.
By the uniqueness of the expansion in~\eqref{Gexp},
\begin{equation}\label{Eoutside}
 E_2G=F_k\sum_{0\le2j\le k}(E_2g_j)X^j\notin V_{h+2}.
\end{equation}
If $2h\not\equiv1\pmod\ell$, then $L_{1/2}(G)\notin V_{h+2}$ by
\eqref{stable}, \eqref{Lsplit} and \eqref{Eoutside}. This proves \eqref{fil}.
\end{proof}

We now prove the main result of this section. Following Ahlgren and
Castillo \cite[proof of Proposition~3.2]{AC}, we obtain an analogue of
the differential congruence of Ahlgren and Boylan \cite[Eq.~(3.11)]{AB}.

\begin{theorem}\label{diffthm}
Let $1\le k<\ell$. If \eqref{canonical} holds for all $\beta\in\B_k$, then
there exist $a,b\in\F_\ell$, independent of $\beta$, such that the series
$F(q):=f_{k,\beta}$, $\beta\in\B_k$, satisfy
\begin{equation}\label{diffeq}
 (-\theta_\tau)^{(\ell+3)/2}(F)\equiv aE_4F+
 b\bigl(12\theta_\tau-\tfrac32 E_2\bigr)
  \bigl(12\theta_\tau+\tfrac12 E_2\bigr)F\pmod \ell.
\end{equation}
\end{theorem}

\begin{proof}
For $m\ge0$ and $r\in k/2+\Z$, we have
$L_{1/2}(q^m\zeta^r)=(12m+k-6r^2/k)q^m\zeta^r$. By \eqref{delta} and
Fermat's little theorem,
$$
 \left(12m+k-\frac{6r^2}{k}\right)^{\ell-1}
 \equiv\bigl(12(m-\delta_{\ell,k,r})\bigr)^{\ell-1}
 \equiv\begin{cases}
  0 & \ell\mid m-\delta_{\ell,k,r},\\
  1 & \ell\nmid m-\delta_{\ell,k,r}
 \end{cases}\pmod \ell.
$$
Since \eqref{canonical} holds for all $\beta\in\B_k$, it follows from
\eqref{star} and \eqref{starcoeff} that
\begin{equation}\label{fermat}
 L_{1/2}^{\ell-1}(F_k)\equiv F_k-F_k^*\equiv F_k\pmod\ell.
\end{equation}

Since $F_k\in V_0$, Lemma~\ref{lemfil} gives
$L_{1/2}^{(\ell+3)/2}(F_k)\in V_{(\ell+3)(\ell+1)/2}$.
Let $j\le (\ell+5)/2$ be the largest integer such that
$$
 L_{1/2}^{(\ell+3)/2}(F_k)\in V_{(\ell+3)(\ell+1)/2-j(\ell-1)}.
$$
Suppose that $j\le(\ell+3)/2$. We claim that for every integer $i$ with
$(\ell+3)/2\le i\le \ell-1$,
\begin{equation}\label{induction}
 L_{1/2}^i(F_k)\in V_{i(\ell+1)-j(\ell-1)}\setminus V_{i(\ell+1)-(j+1)(\ell-1)}.
\end{equation}
For $i=(\ell+3)/2$, \eqref{induction} follows from the maximality of $j$.
For $(\ell+3)/2\le i<\ell-1$, we have $\ell<2(i+j)-1<3\ell$.
Since $2(i+j)-1$ is odd, we have $\ell\nmid 2(i+j)-1$ and hence
$$
 2\bigl(i(\ell+1)-j(\ell-1)\bigr)-1\equiv 2(i+j)-1\not\equiv0\pmod \ell.
$$
Applying \eqref{fil} with $h=i(\ell+1)-j(\ell-1)$ for $(\ell+3)/2\le i\le \ell-2$,
we obtain \eqref{induction} by induction.
In particular, \eqref{induction} with $i=\ell-1$ gives
$$
 L_{1/2}^{\ell-1}(F_k)\notin V_{(\ell-j)(\ell-1)}.
$$
This contradicts \eqref{fermat}, since $F_k\in V_0\subseteq V_{(\ell-j)(\ell-1)}$
by Lemma~\ref{lemfil}. Hence $j=(\ell+5)/2$ and
$$
 L_{1/2}^{(\ell+3)/2}(F_k)\in V_{(\ell+3)(\ell+1)/2-(\ell+5)(\ell-1)/2}=V_4.
$$
As $\ell\nmid12$, it follows from \eqref{span} that there exist $a,b\in\F_\ell$
such that
$$
 \left(-\frac{L_{1/2}}{12}\right)^{(\ell+3)/2}(F_k)
  \equiv aE_4F_k+bL_2L_0(F_k)\pmod \ell.
$$
Comparing coefficients of $\zeta^\beta$ and using \eqref{coeff} and
\eqref{normalize}, we obtain \eqref{diffeq}
for all $\beta\in\B_k$.
\end{proof}

\begin{remark}
For $k=1$, \eqref{diffeq} is equivalent to the differential congruence of
Ahlgren and Boylan \cite[Eq.~(3.11)]{AB} for $p(n)$.
\end{remark}

\section{The main theorem}\label{sec:main}

We first recall Ramanujan's circular summation
\cite[p.~54]{Ram} (see also \cite[Entry~1.1]{BGY}).
Following Chan, Liu and Ng \cite[Eq.~(2.7)]{CLN}, with $q$ replaced
by $q^{1/2}$, let
$$
  \Theta_k(q):=\sum_{j=0}^{k-1}
    \sum_{\substack{m_1,\ldots,m_k\in\Z\\m_1+\cdots+m_k=j}}
      q^{(k(m_1^2+\cdots+m_k^2)-j^2)/2}.
$$

Berkovich, Garvan and Yesilyurt \cite[Theorem~3.1]{BGY} proved a
generating function identity equivalent to \eqref{kol}. They used this
identity in \cite[Theorem~3.3, Eq.~(3.14)]{BGY} to show that for $k=5,7,11$,
\begin{equation}\label{circular}
\begin{aligned}
  \Theta_k(q)
  &=k\prod_{h\ge1}(1-q^{kh})^k
    \sum_{n\ge1}\left(1+\left(\frac{-2n}{k}\right)\right)
    p\left(n-\frac{k^2-1}{24}\right)q^n\\
  &\quad+\frac{\prod_{h\ge1}(1-q^{kh})^k}{\prod_{h\ge1}(1-q^{k^2h})}.
\end{aligned}
\end{equation}
For $k\in\{5,7,11\}$, let $N$ be a positive integer such that
$-2N$ is a nonzero square modulo $k$.
Dividing both sides of \eqref{circular} by $\prod_{h\ge1}(1-q^{kh})^k$
and comparing coefficients of $q^N$, we obtain
\begin{equation}\label{circularcoeff}
  [q^N]\frac{\Theta_k(q)}{\prod_{h\ge1}(1-q^{kh})^k}
    =2k\,p\left(N-\frac{k^2-1}{24}\right).
\end{equation}

We now give the analogue of \eqref{kol} for $\beta<k/2$.

\begin{theorem}\label{kolanalogue}
For $k=5,7,11$ and $\beta\in\B_k$ with $\beta<k/2$, we have
$$
  \cp_{k,\beta}(n)=k\,p\left(kn+\frac{2k^2+1-12\beta^2}{24}\right)
  \qquad(n\ge0).
$$
\end{theorem}

\begin{proof}
Applying \eqref{coeff} to $F_1$ with $r=1/2-m$ and replacing $\tau$ by
$k\tau$, we obtain
$$
  [\zeta^{1/2-m}]F_1(k\tau,z)
    =q^{\frac{k}{2}((1/2-m)^2-1/4)}C\Psi_{1,1/2}(q^k)
    =\frac{q^{km(m-1)/2}}{\prod_{h\ge1}(1-q^{kh})}
    \qquad(m\in\Z).
$$
In the inner sum for $\Theta_k(q)$, the condition $m_1+\cdots+m_k=j$ gives
$$
  \frac{k(m_1^2+\cdots+m_k^2)-j^2}{2}
    =\frac{k}{2}\sum_{i=1}^k m_i(m_i-1)+\frac{j(k-j)}{2}.
$$
It follows from $F_k=F_1^k$ that
\begin{equation}\label{circularexp}
\begin{aligned}
  \frac{\Theta_k(q)}{\prod_{h\ge1}(1-q^{kh})^k}
    &=\sum_{j=0}^{k-1}q^{j(k-j)/2}[\zeta^{k/2-j}]F_k(k\tau,z)\\
    &=C\Psi_{k,k/2}(q^k)+2\sum_{1\le j<k/2}
       q^{j(k-j)/2}C\Psi_{k,k/2-j}(q^k),
\end{aligned}
\end{equation}
where we have used \eqref{coeff} in the form
$$
  [\zeta^{k/2-j}]F_k(k\tau,z)=[\zeta^{j-k/2}]F_k(k\tau,z)
    =C\Psi_{k,k/2-j}(q^k)\qquad(1\le j<k/2).
$$

Since $k$ is prime, the squares $j^2$ with $0\le j<k/2$ are distinct modulo $k$.
For $1\le j<k/2$ and $N:=kn+j(k-j)/2$, we have
$-2N\equiv j^2\not\equiv0\pmod k$. Hence only the term indexed by $j$
contributes to the coefficient of $q^N$. By \eqref{circularcoeff} and
\eqref{circularexp},
$$
  2\cp_{k,k/2-j}(n)
    =2k\,p\left(kn+\frac{j(k-j)}{2}-\frac{k^2-1}{24}\right).
$$
The result follows with $j=k/2-\beta$.
\end{proof}

\begin{cor}\label{basic}
Let $\ell\in\{5,7,11\}$ and $k\in\{1,5,7,11\}\setminus\{\ell\}$.
Then \eqref{canonical} holds for all $\beta\in\B_k$ and all $n\ge0$.
\end{cor}

\begin{remark}
For $k=1$ this is \eqref{ram5}--\eqref{ram11}. For $k=5,7,11$, the case
$\beta=k/2$ is due to Ahlgren, Andersen and Dicks \cite[Eq.~(1.7)]{AAD},
and the case $\beta<k/2$ follows from Theorem~\ref{kolanalogue} and
\eqref{ram5}--\eqref{ram11}.
\end{remark}

We next show that, for fixed $\ell$, the validity of \eqref{canonical}
for all $\beta\in\B_k$ depends only on $k$ modulo $\ell$.

\begin{theorem}\label{shift}
The congruence
\begin{equation}\label{shiftk}
  \cp_{k,\beta}(\ell n+\delta_{\ell,k,\beta})\equiv0\pmod \ell
\end{equation}
holds for all $\beta\in\B_k$ if and only if, with $k$ replaced by
$k+\ell$, it holds for all $\beta\in\B_{k+\ell}$.
\end{theorem}

\begin{proof}
Applying \eqref{starcoeff} to \eqref{shiftk} for $k$ and $k+\ell$,
we see that it suffices to show that $F_k^*\equiv0\pmod\ell$ if and
only if $F_{k+\ell}^*\equiv0\pmod\ell$.
As in Garvan and Sellers \cite[proof of Theorem~2.2]{GS},
the binomial theorem gives
$$
  F_{k+\ell}(\tau,z)=F_k(\tau,z)F_1(\tau,z)^\ell
    \equiv F_k(\tau,z)F_1(\ell\tau,\ell z)\pmod \ell.
$$
It follows from \eqref{star} with $k$ replaced by $k+\ell$ that
\begin{equation}\label{shiftproduct}
  F_{k+\ell}^*(\tau,z)\equiv
    \sum_{\substack{n,j\ge0\\r\in k/2+\Z,\ r'\in1/2+\Z\\
      n+\ell j\equiv\delta_{\ell,k+\ell,r+\ell r'}\pmod \ell}}
    \bigl([q^n\zeta^r]F_k\bigr)\bigl([q^j\zeta^{r'}]F_1\bigr)
    q^{n+\ell j}\zeta^{r+\ell r'}\pmod \ell.
\end{equation}
For $r\in k/2+\Z$ and $r'\in1/2+\Z$, we have $r+\ell r'\in(k+\ell)/2+\Z$. By \eqref{delta},
$$
  n+\ell j-\delta_{\ell,k+\ell,r+\ell r'}
    \equiv n+\frac{k+\ell}{12}-\frac{(r+\ell r')^2}{2(k+\ell)}
    \equiv n-\delta_{\ell,k,r}\pmod \ell.
$$
It follows from \eqref{star} and \eqref{shiftproduct} that
\begin{equation}\label{starshift}
  F_{k+\ell}^*(\tau,z)\equiv F_k^*(\tau,z)F_1(\ell\tau,\ell z)\pmod \ell.
\end{equation}
The forward implication is immediate. If $F_k^*\not\equiv0\pmod\ell$,
let $N$ be the least exponent with $[q^N]F_k^*\not\equiv0\pmod\ell$.
Since $[q^0]F_1(\ell\tau,\ell z)=\zeta^{\ell/2}+\zeta^{-\ell/2}$,
\eqref{starshift} gives
$$
 [q^N]F_{k+\ell}^*\equiv
 (\zeta^{\ell/2}+\zeta^{-\ell/2})[q^N]F_k^*\not\equiv0\pmod\ell,
$$
as both factors are nonzero Laurent polynomials over $\F_\ell$.
\end{proof}

By Corollary~\ref{basic} and Theorem~\ref{shift}, it remains to prove the
necessity of the conditions in Theorem~\ref{main} for $1\le k<\ell$.
We first obtain a necessary condition on the initial exponent of a solution
of \eqref{diffeq}.

\begin{lemma}\label{initial}
Let $a,b\in\F_\ell$ and let $\lambda$ be a rational number with denominator
prime to $\ell$. Suppose that the formal $q$-series
$$
  F(q):=q^{-\lambda}\sum_{n\ge0}c_nq^n,\qquad
  c_n\in\F_\ell,\quad c_0\not\equiv0\pmod \ell,
$$
satisfies \eqref{diffeq}. Then
\begin{equation}\label{initialeq}
  \lambda^{(\ell+3)/2}\equiv P(\lambda)\pmod \ell,
\end{equation}
where $P(x):=a+b(12x+3/2)(12x-1/2)$. The congruence \eqref{initialeq}
has at most four incongruent solutions modulo $\ell$.
\end{lemma}

\begin{proof}
Both $E_2$ and $E_4$ have constant term $1$. Comparing the coefficients
of $q^{-\lambda}$ in \eqref{diffeq}, we obtain
$$
  \lambda^{(\ell+3)/2}c_0
  \equiv\bigl(a+b(-12\lambda-3/2)(-12\lambda+1/2)\bigr)c_0\pmod \ell.
$$
Cancelling $c_0$ gives \eqref{initialeq}. For any solution $\lambda$ of
\eqref{initialeq}, Fermat's little theorem gives
\begin{equation}\label{quartic}
  P(\lambda)^2\equiv\lambda^4\pmod \ell.
\end{equation}
Since
\begin{equation}\label{Pdiff}
  P(x)-P(y)=12b(x-y)\bigl(12(x+y)+1\bigr),
\end{equation}
we have $P(0)=P(-1/12)$ and hence $P(x)\ne\pm x^2$ in $\F_\ell[x]$.
Thus $P(x)^2-x^4$ is a nonzero
polynomial of degree at most $4$, and the result follows from \eqref{quartic}.
\end{proof}

We now return to the proof of Theorem~\ref{main}.

\begin{theorem}\label{kbound}
Let $1\le k<\ell$. If \eqref{canonical} holds for all $\beta\in\B_k$, then
$k\le7$.
\end{theorem}

\begin{proof}
For $\beta\in\B_k$, \eqref{Fk} and \eqref{coeff} give
$\cp_{k,\beta}(0)=\binom{k}{k/2-\beta}$. Since $k<\ell$, we have
\begin{equation}\label{constantterm}
  \cp_{k,\beta}(0)\not\equiv0\pmod \ell.
\end{equation}
Let $a,b$ be as in Theorem~\ref{diffthm} and $P(x)$ as in
Lemma~\ref{initial}. Applying the lemma to $f_{k,\beta}$ with
$\lambda:=\beta^2/(2k)-k/12\equiv\delta_{\ell,k,\beta}\pmod \ell$, we obtain
\begin{equation}\label{deltaeq}
  \delta_{\ell,k,\beta}^{(\ell+3)/2}\equiv P(\delta_{\ell,k,\beta})\pmod \ell
  \qquad(\beta\in\B_k).
\end{equation}
For $\beta,\beta'\in\B_k$ with $\beta<\beta'$, \eqref{delta} and the inequalities
$0<\beta'-\beta\le\beta'+\beta\le k<\ell$ give
$$
  \delta_{\ell,k,\beta'}-\delta_{\ell,k,\beta}
  \equiv\frac{(\beta'-\beta)(\beta'+\beta)}{2k}\not\equiv0\pmod \ell.
$$
Hence \eqref{initialeq} has at least $|\B_k|$ distinct solutions.
By Lemma~\ref{initial}, $\lfloor k/2\rfloor+1=|\B_k|\le4$, so $k\le7$.
\end{proof}

By Theorem~\ref{kbound}, it remains to consider $1\le k\le7$.
We use the known results for $\cf_k(n)$ when $k=1,2,5,7$ and
\eqref{deltaeq} when $k=3,4,6$.

\begin{theorem}\label{eightpairs}
Let $1\le k\le7$ and $k<\ell$. If \eqref{canonical} holds for all
$\beta\in\B_k$, then
$$
  (k,\ell)\in\{(1,5),(2,5),(1,7),(4,7),(5,7),(1,11),(5,11),(7,11)\}.
$$
\end{theorem}

\begin{proof}
For $\beta=k/2$, \eqref{delta} gives $24\delta_{\ell,k,k/2}\equiv k\pmod \ell$, and
\eqref{canonical} becomes
$$
  \cf_k(\ell n+\delta_{\ell,k,k/2})\equiv0\pmod \ell.
$$
Congruences of this form were classified by Ahlgren and Boylan
\cite[Theorem~1]{AB} for $k=1$, by Dewar \cite[Theorem~1.1]{Dewar}
for $k=2$, and by Ahlgren and Castillo \cite[Theorem~1.1]{AC} for
$k=5,7$. Under the restriction $k<\ell$, these results give the seven
pairs in the statement other than $(4,7)$.

It remains to consider $k=3,4,6$. Let $P$ be as in the proof of
Theorem~\ref{kbound}. Taking $n=0$ in \eqref{canonical}, we
see from \eqref{constantterm} that $\delta_{\ell,k,\beta}\not\equiv0\pmod \ell$
for all $\beta\in\B_k$. From \eqref{deltaeq} and Euler's criterion
$$
  u^{(\ell-1)/2}\equiv\left(\frac{u}{\ell}\right)\pmod \ell,
$$
we have
\begin{equation}\label{deltaeuler}
  P(\delta_{\ell,k,\beta})\equiv\delta_{\ell,k,\beta}^2
  \left(\frac{\delta_{\ell,k,\beta}}{\ell}\right)\pmod \ell
  \qquad(\beta\in\B_k).
\end{equation}

For $k=3$, we have $\delta_{\ell,3,\beta}\equiv(4\beta^2-6)/24\pmod \ell$.
It follows from \eqref{Pdiff} that
$P(1/8)\equiv P(-5/24)\pmod \ell$.
Since
$$
  \left(\frac{u/v}{\ell}\right)=\left(\frac{uv}{\ell}\right)
  \qquad(u,v\in\Z,\ \ell\nmid v),
$$
we deduce from \eqref{deltaeuler} that
$$
  9\left(\frac{2}{\ell}\right)\equiv25\left(\frac{-30}{\ell}\right)\pmod \ell.
$$
Hence $\ell\mid(25-9)$ or $\ell\mid(25+9)$, so that $\ell=17$. But
$$
  \cf_3(\delta_{17,3,3/2})=\cf_3(15)=252727\equiv5\pmod{17},
$$
contrary to \eqref{canonical}.

For $k=4$, we have $\delta_{\ell,4,\beta}\equiv(3\beta^2-8)/24\pmod \ell$.
The three residues are $1/6$, $-5/24$ and $-1/3$. Taking $x=1/6$
and $y=-5/24,-1/3$ in \eqref{Pdiff} and eliminating $b$, we obtain
$$
  11P(1/6)\equiv8P(-5/24)+3P(-1/3)\pmod \ell.
$$
Substitution of \eqref{deltaeuler} gives
$$
  22\left(\frac{6}{\ell}\right)-25\left(\frac{-30}{\ell}\right)
  -24\left(\frac{-3}{\ell}\right)\equiv0\pmod \ell.
$$
The absolute value of the left-hand side is $21$, $23$, $27$ or $71$.
Thus $\ell=7,23$ or $71$. The last two primes are excluded by
\begin{align*}
  \cf_4(\delta_{23,4,2})&=\cf_4(4)=777\equiv18\pmod{23},\\
  \cf_4(\delta_{71,4,2})&=\cf_4(12)=531091\equiv11\pmod{71}.
\end{align*}
It follows that $\ell=7$.

For $k=6$, we have $\delta_{\ell,6,\beta}\equiv(\beta^2-6)/12\pmod \ell$.
For $\beta=2,0,3$, the corresponding residues are $-1/6$, $-1/2$,
$1/4$, respectively. Taking $x=1/4$ and $y=-1/6,-1/2$ in \eqref{Pdiff}
and eliminating $b$, we obtain
$$
  9P(-1/6)+5P(-1/2)\equiv14P(1/4)\pmod \ell.
$$
By \eqref{deltaeuler},
$$
  2\left(\frac{-6}{\ell}\right)+10\left(\frac{-2}{\ell}\right)-7\equiv0\pmod \ell.
$$
The left-hand side is $5$, $-15$, $1$ or $-19$. As $6<\ell$, we obtain
$\ell=19$. However,
$$
  \cf_6(\delta_{19,6,3})=\cf_6(5)=24948\equiv1\pmod{19},
$$
contrary to \eqref{canonical}.
\end{proof}

\begin{proof}[Proof of Theorem~\ref{main}]
The sufficiency of (i)--(iii) follows from Corollary~\ref{basic} and
Theorem~\ref{shift}, since $7\equiv2\pmod5$ and $11\equiv4\pmod7$.

Conversely, suppose that \eqref{canonical} holds for all $\beta\in\B_k$.
By Theorem~\ref{shift} and the assumption $\ell\nmid k$, it suffices to
consider $1\le k<\ell$. Theorem~\ref{kbound} gives $k\le7$. The eight pairs
in Theorem~\ref{eightpairs} are precisely those satisfying (i)--(iii)
in this range.
\end{proof}

\section{Miscellaneous observations}\label{sec:misc}

\subsection*{Congruences for a fixed \texorpdfstring{$\beta$}{beta}}
When $k$ is prime, Theorem~\ref{main} also determines the canonical Ramanujan-type
congruences for $\cp_{k,\beta}$ with $\beta$ fixed. We give a sketch of the proof.

Let $k$ and $\ell$ be primes with $\ell\nmid6k$, and let $\beta\in\B_k$. Let $B_j=\left(\begin{smallmatrix}1&0\\-j&1\end{smallmatrix}\right)$ for $j\in\Z$.
For $k\ge5$, one can deduce from the transformation formulas of the author and Zhu
\mbox{\cite[Theorem~1.1]{CZ}}~that
\begin{equation}\label{sumf}
 \sum_{j=0}^{k-1}f_{k,\beta}|_{-1/2}B_{24\ell^2j}
 =f_{k,k/2}+2\sum_{\gamma\in\B_k\setminus\{k/2\}}f_{k,\gamma}.
\end{equation}

For $R=\{0,24k,\ldots,24k(\ell-1)\}$, let $U_\ell^R(g):=\frac1\ell\sum_{x\in R}g\bigl(\frac{\tau+x}\ell\bigr)$
as in \mbox{\cite[Definition~5.1]{CZ}}.
With the aid of \mbox{\cite[Theorem~4.2]{CZ}}, one can deduce from
\mbox{\cite[Lemma~5.4]{CZ}} that
\begin{equation}\label{commute}
 U_\ell^R(f_{k,\beta})|_{-1/2}B_{\ell j}
 =U_\ell^R(f_{k,\beta}|_{-1/2}B_{\ell^2j})\qquad(j\in\Z).
\end{equation}
Applying $U_\ell^R$ to \eqref{sumf} and using \eqref{commute}, we obtain
\begin{equation}\label{sumu}
 \sum_{j=0}^{k-1}U_\ell^R(f_{k,\beta})|_{-1/2}B_{24\ell j}
 =U_\ell^R(f_{k,k/2})+2\sum_{\gamma\in\B_k\setminus\{k/2\}}U_\ell^R(f_{k,\gamma}).
\end{equation}

One can verify that the space spanned by $U_\ell^R(f_{k,\gamma})$, $\gamma\in\B_k$,
satisfies the hypotheses of Raum's theorem \mbox{\cite[Theorem~2.2]{Raum}}
for the metaplectic cover of $\Gamma(\ell)$, with kernel of level dividing $24k\ell$
(cf.~\mbox{\cite[p.~45]{CZ}}).
If $U_\ell^R(f_{k,\beta})\equiv0\pmod \ell$ for some $\beta\in\B_k$, then
applying this theorem to each $B_{24\ell j}\in\Gamma(\ell)$ in \eqref{sumu} gives
\begin{equation}\label{all}
 U_\ell^R(f_{k,k/2})+2\sum_{\gamma\in\B_k\setminus\{k/2\}}U_\ell^R(f_{k,\gamma})
 \equiv0\pmod \ell.
\end{equation}
For distinct $\alpha,\gamma\in\B_k$, $(\alpha^2-\gamma^2)/(2k)\notin\Z$.
Comparing coefficients of $q^{n+(\delta_{\ell,k,\gamma}+k/12-\gamma^2/(2k))/\ell}$
in \eqref{all} and using \eqref{delta} and \eqref{fk}, we obtain \eqref{canonical} for all $\beta\in\B_k$.
For $k=3$, \eqref{sumf} and \eqref{sumu} hold with $24$ replaced by $8$.
For $k=2$, we use
$f_{2,\beta}|_{-1/2}B_{6\ell^2}=-f_{2,1-\beta}$ in place of \eqref{sumf}
(see \mbox{\cite[Example~1.2]{CZ}}).
Theorem~\ref{main} now gives the following result.

\begin{prop}\label{single}
Let $k$ be a prime and let $\beta\in\B_k$ be fixed.
Then \eqref{canonical} holds if and only if one of \textup{(i)}--\textup{(iii)} of Theorem~\ref{main} is satisfied.
\end{prop}

It would be interesting to know whether a similar argument can be used to
classify the congruences \eqref{canonical} for arbitrary $k$ and fixed $\beta\in\B_k$.
For composite $k$, however, \eqref{canonical} for one $\beta$ may not imply
\eqref{canonical} for all $\beta\in\B_k$. For example, our computations suggest that for all $n\ge0$,
\begin{align}
 \cp_{56,7}(13n+2)&\equiv0\pmod{13},\label{obsseven}\\
 \cp_{56,21}(13n+12)&\equiv0\pmod{13},\label{obstwentyone}
\end{align}
whereas $\cp_{56,0}(\delta_{13,56,0})=\cp_{56,0}(4)\equiv5\pmod{13}$. We have verified \eqref{obsseven} and
\eqref{obstwentyone} for $0\le n\le100000$, but have no proof of either congruence.

\subsection*{Congruences on prime power progressions}
For $k=3$ and $\ell=5$, Proposition~\ref{single} shows that
\eqref{canonical} holds for neither $\beta=1/2$ nor $\beta=3/2$.
However, it follows from
\mbox{\cite[Theorem~1.4]{CZ}}
that for all $n\ge0$,
\begin{align}
 \cp_{3,1/2}(25n+5)&\equiv0\pmod5,\label{threehalf}\\
 \cp_{3,3/2}(25n+22)&\equiv0\pmod5.\label{threethreehalves}
\end{align}
The congruences \eqref{threehalf} and \eqref{threethreehalves} show that
a canonical Ramanujan-type congruence modulo $\ell$ may hold on an arithmetic
progression with common difference $\ell^a$ for some $a>1$, even when
\eqref{canonical} fails.

For a positive integer $a$ and $\beta\in\B_k$, let $0\le\delta_{\ell^a,k,\beta}<\ell^a$
be the unique integer satisfying
$$
 24k\delta_{\ell^a,k,\beta}\equiv12\beta^2-2k^2\pmod{\ell^a}.
$$
It would be interesting to determine all triples $(k,\ell,a)$ for which the congruence
\begin{equation}\label{generalpower}
 \cp_{k,\beta}(\ell^a n+\delta_{\ell^a,k,\beta})\equiv0\pmod \ell
\end{equation}
holds for all $\beta\in\B_k$ and all $n\ge0$.

\begin{conj}\label{firstpower}
Let $m$ be a positive integer and let $k=2+7^{2m}$. For any positive integer $a$,
the congruence
$$
 \cp_{k,\beta}(7^a n+\delta_{7^a,k,\beta})\equiv0\pmod7
$$
holds for all $\beta\in\B_k$ and all $n\ge0$ if and only if $a\ge2m+1$.
\end{conj}

Conjecture~\ref{firstpower} would imply that, even for $\ell=7$, the least positive
integer $a$ for which \eqref{generalpower} holds for all $\beta\in\B_k$ and all
$n\ge0$ can be arbitrarily large as $k$ varies.

\subsection*{Noncanonical congruences}
It is also of interest to consider Ramanujan-type congruences other than
\eqref{canonical}.
For $\beta\in\B_k$ and an integer $0\le\delta<\ell$, we call a congruence of the form
\begin{equation}\label{noncanonical}
 \cp_{k,\beta}(\ell n+\delta)\equiv0\pmod \ell
\end{equation}
noncanonical if $\delta\ne\delta_{\ell,k,\beta}$.

For the pairs $(k,\ell)$ in Theorem~\ref{main}, the following conjecture
would extend the conclusion of Garthwaite and Jameson
\mbox{\cite[Corollary~8]{GJ}}
to all $\beta\in\B_k$.

\begin{conj}
Suppose that $k$ and $\ell$ satisfy one of the conditions \textup{(i)}--\textup{(iii)}
of Theorem~\ref{main} and let $\beta\in\B_k$ be fixed.
Then \eqref{noncanonical} holds if and only if $\delta=\delta_{\ell,k,\beta}$.
\end{conj}

For other pairs $(k,\ell)$, however, noncanonical congruences may occur.
For example, our calculations suggest that for all $n\ge0$,
\begin{equation}\label{nc33}
 \cp_{24,3}(5n+3)\equiv0\pmod5.
\end{equation}
We have verified \eqref{nc33} for $0\le n\le100000$ and give no proof here.

A natural problem is to classify all noncanonical congruences of the form \eqref{noncanonical}.

\subsection*{Internal congruences}
A conjecture of the author and Zhu
\mbox{\cite[Conjecture~7.13]{CZ}}
suggests a further question concerning internal congruences.
For $\beta\in\B_k$, let $\beta'$ be the unique element of $\B_k$ satisfying
$\beta'\equiv\pm \ell\beta\pmod k$. As usual, $\cp_{k,\beta}(n)=0$ for $n<0$.
We ask for which pairs $(k,\ell)$ there is an integer $0\le x_k<\ell$ such that
\begin{equation}\label{internal}
 \cp_{k,\beta'}\!\left(\ell^2n+\frac{k(\ell^2-1)}{12}
 -\frac{\ell^2\beta^2-{\beta'}^2}{2k}\right)
 \equiv x_k\cp_{k,\beta}(n)\pmod \ell
\end{equation}
for all $\beta\in\B_k$ and all $n\in\Z$ with
$n\equiv\delta_{\ell,k,\beta}\pmod\ell$.

Our computations suggest that \eqref{internal} holds for each $\ell\in\{5,7,11\}$
and all $1\le k<\ell$. Trivial examples of \eqref{internal} include the cases
covered by Theorem~\ref{main} and, by \eqref{threehalf} and
\eqref{threethreehalves}, the case $k=3$, $\ell=5$ and $x_3=0$.

In analogy with Theorem~\ref{shift}, we conjecture that a nontrivial internal
congruence for $k+\ell$ implies one for $k$. To exclude the trivial cases,
we further require that
\begin{equation}\label{nonvanishing}
 \cp_{k,\beta}(\ell^3n+\delta_{\ell^3,k,\beta})\not\equiv0\pmod \ell
\end{equation}
for some $\beta\in\B_k$ and some $n\ge0$.

\begin{conj}\label{internalconj}
Let $\ell\ge5$ be a prime and let $1\le r<\ell$ be an integer.
The positive integers $k\equiv r\pmod \ell$ satisfying both \eqref{internal}
and \eqref{nonvanishing} are precisely
$$
 k=r+j\ell\qquad(0\le j<m)
$$
for some nonnegative integer $m$.
\end{conj}

If Conjecture~\ref{internalconj} is true, then for each prime $\ell\ge5$ there are
only finitely many $k$ satisfying both \eqref{internal} and \eqref{nonvanishing}.
Moreover, to determine the residue classes modulo $\ell$ containing such integers,
it suffices to consider $1\le k<\ell$.
It would be interesting to determine all such $k$ for a given prime $\ell$.




\end{document}